\documentclass{article}
\usepackage[noblocks]{authblk}
\usepackage{graphicx} 
\usepackage{tikz}
\usetikzlibrary{patterns}
\usepackage{amsmath}
\usepackage{amssymb}
\usepackage[colorlinks=true, linkcolor=blue, citecolor=blue, urlcolor=blue]{hyperref}
\usepackage{amsthm}
\usepackage[T1]{fontenc}

\newtheorem{theorem}{Theorem}[section]
\newtheorem{lemma}[theorem]{Lemma}

\newtheorem{fact}[theorem]{Fact}
\theoremstyle{definition}

\theoremstyle{plain}
\newtheorem{observation}[theorem]{Observation}
\theoremstyle{plain}
\newtheorem{corollary}[theorem]{Corollary}
\theoremstyle{plain}
\newtheorem{proposition}[theorem]{Proposition}

\usepackage{todonotes}
\usepackage[normalem]{ulem}

\newcommand{\stkout}[1]{\ifmmode\text{\sout{\ensuremath{#1}}}\else\sout{#1}\fi}

\newcommand{\cswe}{\sim}
\newcommand{\cswo}{\preceq}
\newcommand{\cswos}{\prec}
\newcommand{\AO}{AO} 
\newcommand{\cT}{\mathcal{T}}
\newcommand{\ct}{t}
\newcommand{\cC}{\mathcal{C}}

\title{Avoiding All Patterns Except One}

\author{Karolína Jediná}
\author{Vít Jelínek}
\affil{Computer Science Institute, Faculty of Mathematics and Physics, Charles University, Prague}

\date{}

\begin{document}

\maketitle

\begin{abstract}
A classical topic in combinatorics is the study of structures that avoid a given forbidden 
pattern. Here we take the opposite approach: we look at structures which avoid all the patterns of 
a given size $k$ except one. For patterns in permutations this viewpoint is not very productive, 
since for any $k\ge 3$, every non-monotone permutation of size more than $k$ contains at least two 
patterns of size $k$. We instead focus on transversals of Ferrers diagrams, and we identify 
permutations with transversals of square diagrams. 

For a permutation pattern $A$ of size $k$, we say that a Ferrers transversal $T$ is $A$-exclusive 
if no permutation of size $k$ is contained in~$T$, except possibly for~$A$. We say that two 
permutations $A$ and $B$ of the same size are co-shape-Wilf equivalent if every Ferrers diagram 
$F$ has the same number of $A$-exclusive transversals as $B$-exclusive ones. The co-shape-Wilf 
order is defined analogously.

We derive an explicit criterion characterizing, for patterns of any size~$k$, whether they are 
co-shape-Wilf equivalent, as well as whether they are comparable in the co-shape-Wilf order. 
Our criterion implies, among other results, that there are at most $2^{O(k)}$ classes of 
co-shape-Wilf equivalence on patterns of size~$k$, that the co-shape-Wilf partial order on these 
classes is a poset whose longest chain has $k$ elements, and that the poset has a unique maximum consisting 
of the class containing the two monotone permutations, as well as 
a unique co-atom consisting of the class containing exactly the non-monotone layered permutations.
\end{abstract}

\section{Introduction}

A \emph{Ferrers diagram} $F$ is a finite set of unit boxes, known as \emph{cells}, arranged 
in rows and columns, such that whenever a cell at a position $(x, y)$ belongs to 
$F$, then $F$ also contains every cell at a position $(x', y')$ such that $1\le x'\le x \land 1\le y' \le y$. 
We use the Cartesian convention of numbering rows from bottom to top and 
columns from left to right, with the bottom-left corner being $(1, 1)$, and `cell $(i,j)$' 
referring to the cell in column $i$ and row~$j$.

\begin{figure}
\centerline{\includegraphics[width=0.7\textwidth]{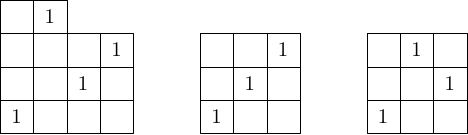}}
\caption{Left: a Ferrers diagram of shape $(4,4,3,3)$ with a transversal (empty boxes are 
taken to be zeros). Middle: the permutation 123, represented as a transversal of the $3\times 3$ 
shape. This permutation is contained in the transversal to its left, induced by columns 1, 3, 4 and 
rows 1, 2, 3. Right: the permutation 132, which is not contained in the left 
transversal.}\label{fig:subdiagram}
\end{figure}

We represent a diagram $F$ with $n$ columns by an $n$-tuple $(a_1, 
\dots, a_n)$, where $a_i$ denotes the height of the $i$-th column of $F$. For instance, the Ferrers 
diagram in Figure~\ref{fig:subdiagram} is represented by $(4, 4, 3, 3)$. 


A \emph{0-1 filling} (or just `filling' for short) of a Ferrers diagram $F$ is a function that 
assigns to each cell of $F$ the value $0$ or~$1$; such cells are then referred to as 0-cells and 
1-cells, respectively. A filling of $F$ is a \emph{transversal} (also known as a `full rook 
placement') if every row and every column of $F$ has exactly one 1-cell. 

A permutation of size $k$ is commonly represented as a sequence $A=(a_1,\allowbreak 
a_2,\allowbreak \dotsc,a_k)$ in which each element of $[k]=\{1,2,\dotsc,k\}$ appears exactly once. 
While we will also use this representation, we will more commonly identify the permutation $A$ with 
the transversal of the $k\times k$ square shape whose 1-cells are precisely the cells $(i,a_i)$ for 
$i\in[k]$.
We let $S_k$ denote the set of all permutations of size~$k$. 

Let $A\in S_k$ be a permutation, represented as a $k\times k$ transversal, and let $T$ be a 
transversal of a Ferrers shape~$F$. We will say that $T$ \emph{contains} $A$ if $T$ has a (not 
necessarily contiguous) square subdiagram equal to $A$, or more formally, if there is a sequence of 
column indices $c_1<c_2<\dotsb<c_k$ and row indices $r_1<r_2<\dotsb<r_k$ of~$F$ with the property 
that all the $k$ chosen rows intersect all the $k$ chosen columns inside $F$, and moreover, for 
every $1\le i,j\le k$, the cell $(c_i,r_j)$ of $T$ has the same value as the cell $(i,j)$ of~$A$. 
If $T$ does not contain $A$, then it \emph{avoids}~$A$.
See again Figure~\ref{fig:subdiagram}.

In this paper, we will be dealing with containment (or avoidance) of a permutation pattern $A$ in 
a transversal $T$ of a Ferrers board. An important special case is when $T$ itself is a permutation, 
in which case the relation coincides with the classical pattern containment order of permutations. 

Our main motivation is the notion of shape-Wilf equivalence, introduced by Backelin, West and 
Xin~\cite{BWX}. Two patterns $A$ and $B$ are \emph{shape-Wilf equivalent} if for every Ferrers 
diagram $F$, the number of $A$-avoiding transversals of $F$ is the same as the number of its 
$B$-avoiding transversals. 

Shape-Wilf equivalence can be straightforwardly extended to sets of permutations, with a set $X$ 
being shape-Wilf equivalent to a set $Y$, when for every Ferrers diagram $F$, the number of 
transversals avoiding all the patterns from $X$ is the same as the number of transversals avoiding 
all the patterns in~$Y$.
Our aim is to investigate the extreme case of this regime, where the sets of patterns being avoided 
contain the whole set $S_k$ except for one pattern. 

\begin{figure}
    \centerline{\includegraphics[width=0.7\textwidth]{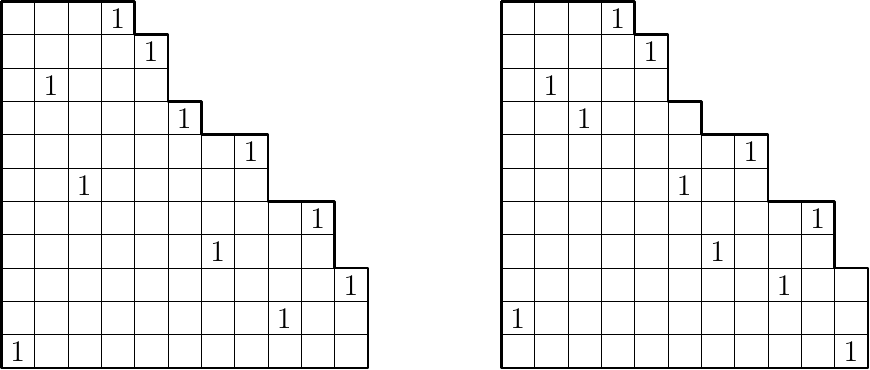}}
    \caption{Two 1324-exclusive transversals of the same Ferrers shape.}\label{fig-excl}
\end{figure}

For a pattern $A\in S_k$, let us say that a transversal $T$ is \emph{$A$-exclusive} if it avoids 
all the patterns from the set $S_k\setminus\{A\}$, or in other words, the only permutation of size 
$k$ that may be contained in $T$ is~$A$; see Figure~\ref{fig-excl} for an example. 
We let $\cT(F,A)$ denote the set of $A$-exclusive transversals
of~$F$, and let $\ct(F,A)$ denote the cardinality of $\cT(F,A)$.

We say that two patterns $A$ and $B$ of size $k$ are 
\emph{co-shape-Wilf equivalent}, denoted $A\cswe B$, if for every Ferrers diagram $F$, $\ct(F,A)$ is equal to $\ct(F,B)$. Note that this 
simply says that the two sets $S_k\setminus\{A\}$ and $S_k\setminus\{B\}$ are shape-Wilf 
equivalent in the standard sense.

Closely related to shape-Wilf equivalence is the notion of shape-Wilf order. We now introduce its 
`complementary' variant. Given two permutations $A$ and $B$ of size $k$, we say that $A$ is 
\emph{co-shape-Wilf dominated} by $B$, denoted $A\cswo B$, if every Ferrers diagram $F$ satisfies the inequality $\ct(F,A)\le \ct(F,B)$. This relation induces a partial order on the co-shape-Wilf equivalence classes 
on~$S_k$, for any~$k$. 

The study of co-shape-Wilf classes and the co-shape-Wilf order relation on them is the topic of 
this paper. Henceforth, whenever we say a pair of permutations is \emph{equivalent} or that one \emph{dominates} the 
other, we refer to co-shape-Wilf equivalence and co-shape-Wilf domination, respectively.

\subsection*{The Results}
Our main achievement is the precise characterization of co-shape-Wilf equivalence and domination in 
terms of the concept of admissible overlaps, which we now introduce.

Let $A$ be a permutation of size $k$, and let $p\le k$ be a non-negative integer. We say that $p$ is an 
\emph{admissible overlap} for $A$ if the leftmost $p$ elements of $A$ induce the same permutation 
$P\in S_p$ as the bottommost $p$ elements of~$A$. In terms of fillings, this means that the first 
$p$ columns of $A$ and the first $p$ rows of $A$ contain the same permutation of size~$p$.

For instance, taking $A=23154$, the leftmost two elements `$23$' form a copy of $12\in S_2$, while 
the bottommost do not, so 2 is not an admissible overlap for~$A$. On the other hand, for $p=4$, both 
the leftmost and the bottommost four symbols induce an occurrence of $2314\in S_4$, so 4 is an 
admissible overlap. 

For a permutation $A\in S_k$, we let $\AO(A)\subseteq \{0,1,\dotsc,k\}$ denote the set of all the 
admissible overlaps of~$A$. Trivially, the set $\AO(A)$ always contains at least the values 
$0$, $1$ and~$k$.

We are now ready to state our main result, which shows that co-shape-Wilf equivalence, as well as 
the corresponding domination order, can essentially be deduced from admissible overlaps alone.

\begin{theorem}[Main result]\label{thm-main}
For every integer $k\ge 1$, the following statements hold:
\begin{enumerate}
\item The two monotone permutations $I_k=(1,2,3,\dotsc,k)$ and $D_k=(k,k-1,\dotsc,2,1)$ are 
co-shape-Wilf equivalent, no non-monotone permutation is equivalent to them, and the two monotone 
permutations dominate all the non-monotone ones.
\item For any two non-monotone permutations $A,B\in S_k$, $B$ dominates $A$ if and only if 
$\AO(A)\subseteq\AO(B)$. Consequently, $A$ and $B$ are equivalent if and only if $\AO(A)=\AO(B)$. 
\end{enumerate}
\end{theorem}

\begin{figure}
\centerline{\includegraphics[width=0.9\textwidth]{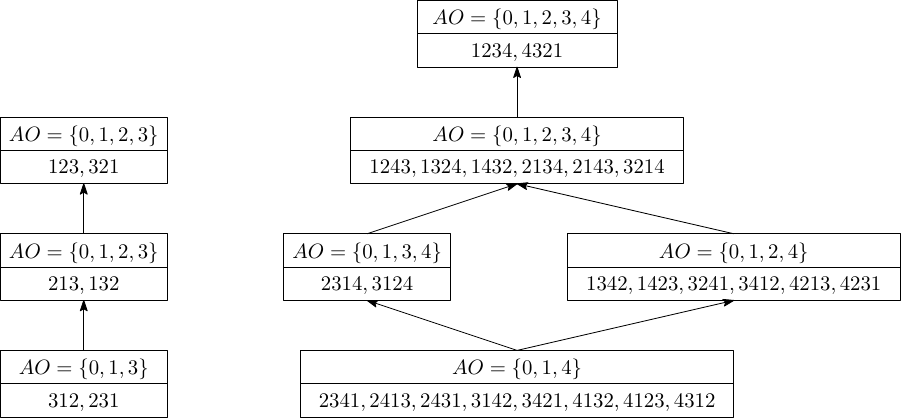}}
\caption{The co-shape-Wilf classes, their admissible overlap sets, and their domination order, for $k=3$ (left) and $k=4$ (right).}\label{fig-poset}
\end{figure}

As an example, Figure~\ref{fig-poset} shows the co-shape-Wilf classes of $S_3$ and $S_4$ together with
the Hasse diagrams of their co-shape-Wilf domination order.

\subsection*{Previous Work}
Backelin, West and Xin~\cite{BWX} have introduced shape-Wilf equivalence, and they have shown that the two monotone
permutations $I_k=(1,2,3,\dotsc,k)$ and $D_k=(k,k-1,\dotsc,1)$ are shape-Wilf equivalent for any~$k$. This has 
generalized the results of West~\cite{WestPhD} and of Babson and West~\cite{BW}, who established respectively the 
cases $k=2$ and $k=3$ of the equivalence. 

Backelin, West and Xin~\cite[Proposition 2.3]{BWX} have also 
shown that shape-Wilf equivalence is preserved by direct sums. To state this property formally, let us introduce the 
needed definition: for permutations $A=(a_1, a_2,\dotsc,a_k)$ and $B=(b_1,b_2,\dotsc,b_\ell)$, their 
\emph{direct sum} $A\oplus B$ is the permutation $(a_1, a_2,\dotsc,a_k,b_1+k, b_2+k,\allowbreak\dotsc,\allowbreak b_\ell+k)\in S_{k+\ell}$.

\begin{fact}[\cite{BWX}]\label{fac-sum} If $A$, $A'$ and $B$ are permutations such that $A$ and $A'$ are shape-Wilf equivalent, then $A\oplus B$ is shape-Wilf equivalent to $A'\oplus B$.
\end{fact}

Stankova and West~\cite{Stankova} showed that the permutations 231 and 312 are shape-Wilf-equivalent as well.
Bloom and Elizalde~\cite{BE} have classified all 2-element subsets of $S_3$ with respect to shape-Wilf equivalence, 
and the recent preprints by Biswas, Shankar and Sivasubramanian~\cite{bss1,bss2} have extended the classification to 
all subsets of~$S_3$. In particular, their classification of 5-element subsets of $S_3$ by shape-Wilf 
equivalence~\cite[Table 5]{bss2} coincides with the co-shape-Wilf classes of $S_3$, which follow as a special case of 
our classification criteria.

Shape-Wilf ordering has received less attention than shape-Wilf equivalence. Stankova~\cite{Stankova07} has 
determined the shape-Wilf dominance order on~$S_3$.

The admissible overlaps play a key part in our classification, which invites the question of which sets can appear 
as $\AO(A)$ for some $A\in S_k$. We already mentioned above that any such set must contain $0$, $1$ and $k$, but this 
is in general not sufficient. The relevant sets have in fact been already characterized by Kim~\cite{Kim}, who studied 
the sets $J(A,B)$ defined as the set of all the values $j$ such that the leftmost $j$ elements of $A$ induce the same 
pattern as the bottommost $j$ elements of~$B$. Thus, $\AO(A)=J(A,A)$ in Kim's notation. Kim referred to the sets 
$J(A,B)$ as \emph{$j_2$-sets} and proved~\cite[Proposition 4.6]{Kim} that a $j_2$-set with maximum element $k$ is in 
fact equal to $J(A,A)=\AO(A)$ for some $A\in S_k$. 

Kim~\cite[Theorem 4.3, Corollary 4.5]{Kim} proceeded to give a combinatorial criterion characterizing 
when a set is a $j_2$-set, and an explicit enumeration in the form of a generating function for the 
$j_2$-sets with maximum element~$k$. 

\begin{fact}[Kim \protect{\cite[Theorem 4.3]{Kim}}]\label{fac-kim}
Let $S$ be a set of nonnegative integers with the largest element $k\ge 2$ and containing $0$ and~$1$. 
Let $0=s_0<s_1<s_2<\dotsb<s_m=k$ be the elements of $S$ in increasing order. Then $S$ is a $j_2$-set 
if and only if for every $i\in[m-1]$ either $s_{i+1}-s_i=1$, or 
$s_{i+1}-s_i\ge s_i-s_{i-1}$. 
\end{fact}

Theorem~\ref{thm-main} implies that for $k\ge 3$, the number of co-shape-Wilf equivalence classes is one
more than the number of $j_2$-sets with maximum~$k$, and their domination order is isomorphic to the poset
obtained from the set-inclusion order of the $j_2$-sets with maximum $k$ by adjoining a new maximum element.

We remark that our description of co-shape-Wilf classes in terms of the $j_2$-sets obtained as admissible 
overlaps has a remarkable parallel in the work of Jaggard~\cite{Jaggard2}, who studied the number of 
involutions containing a given permutation pattern as an exact subsequence (as opposed to an order-isomorphic copy).
Jaggard~\cite[Proposition 3.4]{Jaggard2} showed that the Wilf-type classes for this notion of pattern 
containment are characterized by the 
\emph{$j$-set} of the corresponding pattern $A$, defined as the set of all the indices $j$ such that the first $j$
entries of $A$ induce an involution. 
In addition, Jaggard~\cite[Proposition 3.11]{Jaggard2} has shown that a permutation $A\in S_k$ is layered if and 
only if its $j$-set is equal to $\{0\}\cup [k]$. This is remarkably similar to our Proposition~\ref{pro-layered},
although it does not seem that either of these two results immediately implies the other.

We now proceed with the proofs of our results. In Section~\ref{sec-diag}, we introduce some basic terminology and properties of diagrams and transversals. Then in Section~\ref{sec-proof}, we prove Theorem~\ref{thm-main}, and in Section~\ref{sec-corollary}, we present several results related to the closure properties of the co-shape-Wilf equivalence and the structure of the 
corresponding domination order.

\section{Diagrams and Their Transversals}\label{sec-diag}

The \emph{transpose of a Ferrers diagram} $F$, denoted by $F^T$, is obtained by reflecting $F$ 
across the line $x = y$. The transpose of a 0-1 filling is defined analogously. For a permutation, 
the transpose is more commonly known as the \emph{inverse}.

Let $F$ be a Ferrers diagram with $n$ columns with column heights $h_1\ge h_2\ge\dotsb\ge h_n\ge 1$.
A cell $(i,j)$ of $F$ is a \emph{boundary cell} if the cell $(i+1,j+1)$ does not belong to~$F$. 
One may note that a Ferrers diagram with $n$ (non-empty) columns and $m$ (non-empty) rows has $m+n-1$ 
boundary cells. A boundary cell $(i,j)$ is an \emph{outer corner} of $F$ if neither $(i+1,j)$ nor $(i,j+1)$
is a cell of~$F$. A boundary cell $(i,j)$ is an \emph{inner corner} of $F$ if both cells $(i+1,j)$
and $(i,j+1)$ belong to~$F$. When we follow the boundary of $F$ from the top cell in the first 
column to the rightmost cell in the first row, we encounter an alternating sequence of outer and 
inner corners, which starts and ends with an outer corner. We will call this the \emph{corner sequence} of~$F$.

\begin{figure}
\centering
    \begin{tikzpicture}
        \draw[step=0.75cm,gray,thick] (0, 0) grid (1.5, 4.5);
        \draw (1.49 cm, 4.5 cm) -- (1.5 cm, 4.5 cm) node[anchor=west] {2};
        \draw[step=0.75cm,gray,thick] (1.5, 0) grid (3, 3.75);
        \draw (2.99 cm, 3.75 cm) -- (3 cm, 3.75 cm) node[anchor=west] {3};
        \draw[step=0.75cm,gray,thick] (3, 0) grid (3.75, 2.25);
        \draw (3.74 cm, 2.25 cm) -- (3.75 cm, 2.25 cm) node[anchor=west] {2};
        \draw[step=0.75cm,gray,thick] (3.75, 0) grid (4.5, 0.75);
        \draw (4.49 cm, 0.75 cm) -- (4.5 cm, 0.75 cm) node[anchor=west] {1};
        
        \fill[gray!40!white, draw = black] (0 cm, 4.5 cm) rectangle (0.75 cm, 3.75 cm);
        \fill[gray!40!white, draw = black] (0.75 cm, 3.75 cm) rectangle (1.5 cm, 3 cm);
        \fill[gray!40!white, draw = black] (1.5 cm, 3 cm) rectangle (2.25 cm, 2.25 cm);
        \fill[gray!40!white, draw = black] (2.25 cm, 2.25 cm) rectangle (3 cm, 1.5 cm);
        \fill[gray!40!white, draw = black] (3 cm, 1.5 cm) rectangle (3.75 cm, 0.75 cm);
        \fill[gray!40!white, draw = black] (3.75 cm, 0.75 cm) rectangle (4.5 cm, 0 cm);

        \draw[step=0.75cm,gray,thick] (5.99, 0) grid (7.5, 4.5);
        \draw (7.49 cm, 4 cm) -- (7.5 cm, 4 cm) node[anchor=west] {1};
        \draw[step=0.75cm,gray,thick] (7.5, 0) grid (9, 3.75);
        \draw (8.99 cm, 2.5 cm) -- (9 cm, 2.5 cm) node[anchor=west] {1};
        \draw[step=0.75cm,gray,thick] (9, 0) grid (9.75, 2.25);
        \draw (9.74 cm, 1 cm) -- (9.75 cm, 1 cm) node[anchor=west] {0};
        \draw[step=0.75cm,gray,thick] (9.75, 0) grid (10.5, 0.75);
        
        \fill[gray!40!white, draw = black] (6 cm, 4.5 cm) rectangle (6.75 cm, 3.75 cm);
        \fill[gray!40!white, draw = black] (6.75 cm, 3.75 cm) rectangle (7.5 cm, 3 cm);
        \fill[gray!40!white, draw = black] (7.5 cm, 3 cm) rectangle (8.25 cm, 2.25 cm);
        \fill[gray!40!white, draw = black] (8.25 cm, 2.25 cm) rectangle (9 cm, 1.5 cm);
        \fill[gray!40!white, draw = black] (9 cm, 1.5 cm) rectangle (9.75 cm, 0.75 cm);
        \fill[gray!40!white, draw = black] (9.75 cm, 0.75 cm) rectangle (10.5 cm, 0 cm);
    \end{tikzpicture}
    \caption{The levels of outer and inner corners of a Ferrers diagram, respectively. The cells of level 1 are highlighted.}
\label{fig:height}
\end{figure}
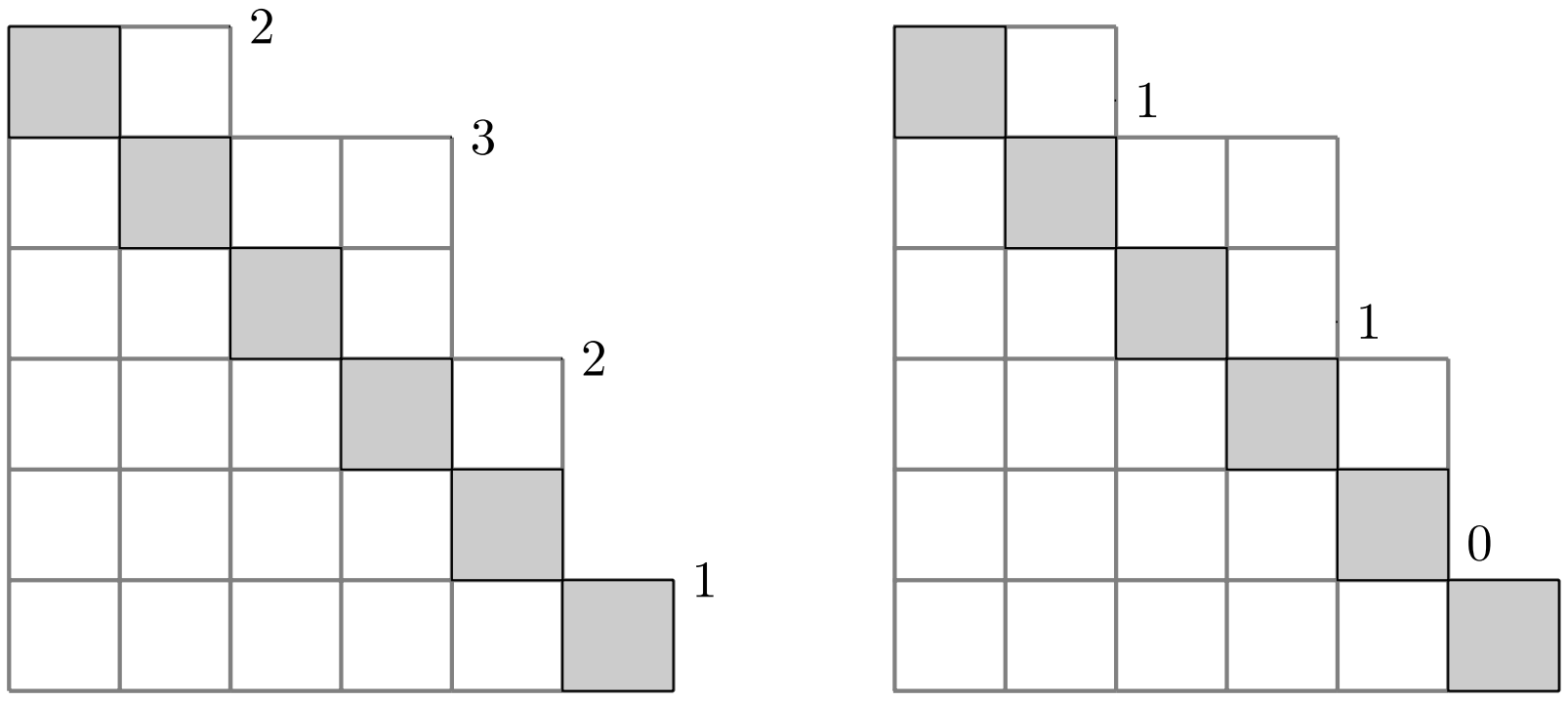

For a Ferrers diagram with $n$ rows and $n$ columns, the \emph{level} of a cell $(i,j)$ is defined 
as $i+j-n$. We will be particularly interested in the levels of $F$'s corners. See Figure~\ref{fig:height}.

Not every Ferrers diagram admits a transversal. We say that a Ferrers diagram is \emph{admissible} if it has at least one transversal. The next simple observation may be assumed as folklore. We omit the proof.

\begin{observation} Let $F$ be a Ferrers diagram with $n$ rows and $n$ columns. Then the following are equivalent:
\begin{itemize}
    \item $F$ is admissible.
    \item Every column $i$ of $F$ has height at least $n-i+1$. 
    \item Every column has a cell of level 1.
    \item Every row $j$ of $F$ has length at least $n-j+1$.
    \item Every row has a cell of level 1.
    \item Every inner corner has non-negative level.
\end{itemize}
\end{observation}

For a cell $c=(i,j)$ in a Ferrers diagram $F$, the \emph{SW-rectangle} of $c$ is the subdiagram 
made of all the cells $(i',j')$ with $i'\le i$ and $j'\le j$. 

\begin{lemma}\label{lem-sw}
Let $F$ be an admissible diagram, let $c=(i,j)$ be its boundary cell, and let $R$ be the SW-rectangle of~$c$. 
Then every transversal of $F$ has exactly $i+j-n$ 1-cells in~$R$; in other words, the number of 1-cells in $R$ 
equals the level of~$c$.
\end{lemma}
\begin{proof}
Fix a transversal $T$ of~$F$. Let $n$ be the number of rows (and therefore also columns) of~$F$.
There are exactly $n-i$ columns to the right of $R$, and they must contain $n-i$ 1-cells of $T$, and there are
$n-j$ rows above $R$ containing $n-j$ 1-cells. Since $c$ is a boundary cell, these two groups of 1-cells are
disjoint, which leaves exactly $n-(n-i)-(n-j)=i+j-n$ 1-cells for $R$.
\end{proof}

We will also need a lemma dealing with distinct patterns in permutations.

\begin{lemma}\label{lem-pats}
For every $k\ge 2$ and every $n>k$, every non-monotone permutation $A=(a_1,\dotsc,a_n)\in S_n$ contains 
at least two distinct permutations of size~$k$.
\end{lemma}
\begin{proof}
Since $A$ is not monotone, it contains a triple of entries in consecutive positions forming a non-monotone 
sequence of values. Fix an $i$ such that $(a_{i-1},a_i,a_{i+1})$ is such a triple. We then have either 
$a_{i-1}< a_i$ and $a_i> a_{i+1}$, or $a_{i-1}> a_i$ and $a_i< a_{i+1}$. Suppose without loss of generality 
that the first option holds.

Let $J=\{j,j+1,\dotsc,j+k\}$ be any set of $k+1$ consecutive indices 
satisfying $\{i-1,i,i+1\}\subseteq J\subseteq [n]$. Let $B\in S_k$ be the subpermutation of $A$ induced by the 
positions in $J\setminus\{j+k\}$ and $B'$ be the subpermutation induced by $J\setminus\{j\}$. We claim 
that $B$ and $B'$ are different. To see this, note that the two elements of $B$ at positions 
$i-j$ and $i-j+1$ are increasing, while in $B'$ the elements at the same two positions are decreasing. 
Thus, $B\neq B'$.
\end{proof}

\section{Proof of the Main Result}\label{sec-proof}
Theorem~\ref{thm-main} is trivial for $k=1$.
To prove it in the remaining cases, let us begin by fixing the value of $k\ge 2$ throughout this 
section, as we consider the $A$-exclusive transversals for various $A\in S_k$. 

It will be useful to distinguish two types of Ferrers diagrams. We will say that a Ferrers diagram $F$ is 
\emph{smooth} if every outer corner of $F$ has level at least~$k$, and we will say that $F$ is \emph{rough} 
otherwise. Note that the assumption that a diagram $F$ is rough (or smooth) implies that its number 
of rows equals its number of columns, otherwise the level of its cells would be undefined.

We will begin by enumerating the $A$-exclusive transversals in smooth diagrams. Recall that $I_k=(1,2,\dotsc,k)$ and
$D_k=(k,k-1,\dotsc,1)$ are the two monotone permutations.

\begin{lemma}\label{lem-monsm}
Every admissible smooth Ferrers diagram has exactly one $I_k$-exclusive transversal and exactly one 
$D_k$-exclusive transversal.
\end{lemma}
\begin{proof}
We first argue that a transversal $T$ of a smooth Ferrers diagram $F$ is $I_k$-exclusive if and only 
if it avoids the permutation 21. 

In one direction, if $T$ avoids $21$, then any permutation of size $k$ contained in $T$ must also avoid $21$. 
But the only such permutation is $I_k$, so $T$ is $I_k$-exclusive.

On the other hand, suppose that $T$ contains 21, induced by columns $i_1<i_2$ and rows $j_1<j_2$. 
The cell $(i_2,j_2)$ is inside the SW-rectangle $R$ of an outer corner~$c$. The corner $c$ has level 
$\ell\ge k$ because $F$ is smooth, and its SW-rectangle contains $\ell$ 1-cells of $T$ by Lemma~\ref{lem-sw}.
In particular, $T$ contains a permutation $A\in S_\ell$ which itself contains 21. By deleting $\ell-k$ entries from 
$A$ but keeping the occurrence of 21, we conclude that $T$ also contains a permutation from $S_k$ different from 
$I_k$, so $T$ is not $I_k$-exclusive.

By an analogous argument, we observe that a transversal of a smooth diagram $F$ is $D_k$-exclusive 
if and only if it avoids 12. 

It is known~\cite[proof of Lemma 1.11]{BW} that every admissible Ferrers shape has exactly one 
transversal avoiding 12 and exactly one avoiding 21. This completes the proof.
\end{proof}

Let us now turn our attention to non-monotone patterns in~$S_k$. 

\begin{lemma}\label{lem-nonsm}
Let $A\in S_k$ be a non-monotone permutation and $F$ a smooth Ferrers diagram. Then $F$ has at most one 
$A$-exclusive transversal. Moreover, $F$ has an $A$-exclusive transversal if and only if every outer corner 
of $F$ has level $k$ and every inner corner of $F$ has a level that belongs to~$\AO(A)$.
\end{lemma}
\begin{proof}
Let $F$ be a smooth Ferrers diagram. Let us first show that if $F$ has an outer corner of level greater 
than~$k$, then it has no $A$-exclusive transversal. Suppose $c$ is an outer corner of $F$ of level $\ell>k$,
and let $T$ be a transversal of~$F$. The SW-rectangle of $c$ contains, by Lemma~\ref{lem-sw}, an 
occurrence of a permutation $B$ of size $\ell$.  

If $B$ is monotone then it contains $I_k$ or $D_k$, and if it is not monotone, it contains at least two permutations
of size $k$ by Lemma~\ref{lem-pats}. Either way, the transversal $T$ is not $A$-exclusive. We conclude that if
$F$ has an outer corner with level greater than $k$, then it has no $A$-exclusive transversal.

Suppose now that all the outer corners of $F$ have level~$k$. Next we prove that if an inner corner $d$ has
a level $\ell$ not belonging to $\AO(A)$, then no $A$-exclusive transversal may exist. 

To see this, let $c$ and $c'$ be the two outer corners adjacent to $d$ in the corner sequence of $F$, 
where $c$ is in the same column as $d$ and $c'$ is in the same row. Let $R(c)$, $R(d)$ and $R(c')$ be the 
respective SW-rectangles of the corners $c$, $d$, and $c'$. Notice that $R(d)=R(c)\cap R(c')$. 

Suppose for contradiction that an $A$-exclusive transversal $T$ of $F$ exists. 
By Lemma~\ref{lem-sw}, both $R(c)$ and $R(c')$ contain $k$ 1-cells of $T$, while 
$R(d)$ contains $\ell$ 1-cells. Since $T$ is $A$-exclusive, both $R(c)$ and $R(c')$ induce a copy of~$A$.
As $R(d)$ contains the $\ell$ leftmost 1-cells of $R(c')$ as well as the $\ell$ bottommost 1-cells 
of $R(c)$, this implies that $\ell\in\AO(A)$, contradicting our assumptions. So $F$ has no $A$-exclusive transversal.

It remains to deal with the situation when all the outer corners of $F$ have level $k$, and all the inner corners
have a level from $\AO(A)$. For such $F$, the lemma claims that exactly one $A$-exclusive transversal exists.

We will prove this by induction on the number of outer corners of~$F$. If $F$ has only one corner, 
then $F$ is the $k\times k$ square, and 
clearly has a unique $A$-exclusive transversal equal to $A$ itself. 

Suppose now that $F$ has $m>1$ outer corners, denoted $c_1,\dotsc,c_m$ in left-to-right order, 
and let $d_i$ denote the inner corner that appears between $c_i$ and $c_{i+1}$ in the corner sequence. 
Necessarily, $c_1$ is in row $n$, and since it has level $k$, it is in column~$k$. Let the next outer
corner $c_2$ have coordinates $(i,j)$, and between these two outer corners, there is the inner corner 
$d_1=(k,j)$. 

Let $\ell=k+j-n$ be the level of~$d_1$. Since $\ell$ is in $\AO(A)$, we know that $\ell\ge 0$, or in other words, 
$n-j\le k$. We create a Ferrers diagram $F^{-}$ by deleting the topmost $n-j$ rows and the 
leftmost $n-j$ columns of~$F$. Note that the deleted columns all have height $n$, since $n-j\le k$ and $F$ has 
exactly $k$ columns of height~$n$, while the deleted rows are precisely the $n-j$ rows of length $k$ in~$F$. 

The deletion has eliminated the corners $c_1$ and $d_1$, while the other corners were preserved and moved 
by $n-j$ steps to the left. Since the number of rows and columns has decreased by $n-j$, the level of every corner 
in $F^{-}$ is the same as it was in~$F$. By induction, $F^{-}$ has a unique $A$-exclusive transversal $T^{-}$.

We will now extend $T^{-}$ into an $A$-exclusive transversal of~$F$. Write $A$ as $(a_1,a_2,\dotsc,a_k)$ and 
call an entry $a_i$ \emph{high} if $a_i>\ell$. Let $H=\{i\in[k];\; a_i \text{ is high}\}$. Note that 
$|H|=k-\ell=n-j$.

Insert into $T^{-}$ a sequence of $n-j$ new empty columns of height $j$ at positions whose indices belong to~$H$. 
Then add on top of this diagram $n-j$ new rows of length~$k$. Insert a 1-cell into each new row 
in such a way that each new 1-cell is placed into a previously empty column, and the $n-j$ 1-cells induce 
the same permutation as the $n-j$ high elements of~$A$. This creates a transversal $T$ of~$F$.

Let us verify that $T$ is $A$-exclusive. First of all, $T$ cannot induce a copy of a permutation $B\in S_k\setminus\{A\}$ 
contained within the bottommost $j$ rows of $F$, since this would mean that the copy of $B$ already existed in $T^{-}$.
Thus, any such copy of $B$ must intersect one of the rows $j+1,\dotsc, n$ of $T$, and therefore must be induced by the
leftmost $k$ columns of~$T$. Let $R(c_1)$, $R(c_2)$ and $R(d_1)$ be the SW-rectangles of $c_1$, $c_2$ and~$d_1$. 
Note that $R(c_1)$ has $k$ columns and $n$ rows and contains $k$ 1-cells, while $R(d_1)$ has $k$ columns, $j$ rows, and
contains $\ell$ 1-cells. 

By construction, the topmost $k-\ell$ 1-cells in $R(c_1)$ are in the columns indexed by $H$ and form the same permutation
as the topmost $k-\ell$ 1-cells of~$A$. The bottommost $\ell$ 1-cells of $R(c_1)$ are exactly the $\ell$ 1-cells in $R(d_1)$.
They are also exactly the leftmost $\ell$ 1-cells in $R(c_2)$. Since $R(c_2)$ induces a copy of $A$, 
and since $\ell$ is in $\AO(A)$, the 1-cells in $R(d_1)$ induce the same permutation as the $\ell$ bottommost values of~$A$.
Together, this shows that $R(c_1)$ contains a copy of $A$, and therefore $T$ is $A$-exclusive.

Finally we must show that $T$ is the only $A$-exclusive transversal of~$F$. Since $T^{-}$ is the unique 
$A$-exclusive transversal of $F^{-}$ by induction, and since the leftmost $k$ columns of $T$ are uniquely
determined by $A$-exclusivity, we conclude that any $A$-exclusive transversal of $F$ must be equal to~$T$.
\end{proof}

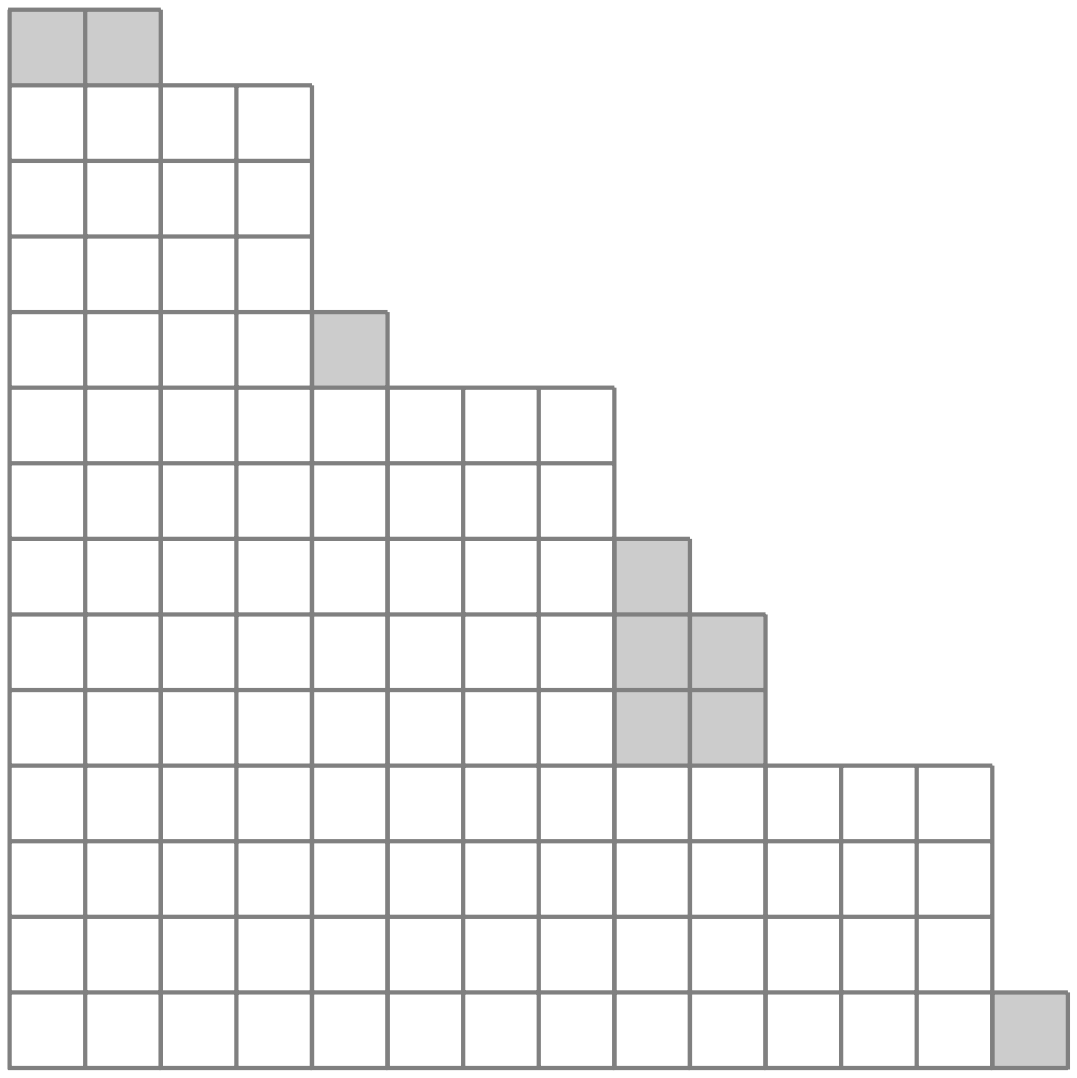
\begin{figure}
    \centering
        \begin{tikzpicture}
        \def\step{0.5}
        \def\fontOfOne{\large}

        \def\x{0 * \step}
        \def\y{0 * \step}
        
        \fill[gray!40!white] (0 * \step + \x, 13 * \step + \y) rectangle (2 * \step + \x, 14 * 
\step + \y);
        \fill[gray!40!white] (4 * \step + \x, 10 * \step + \y) rectangle (5 * \step + \x, 9 * \step 
+ \y);
        \fill[gray!40!white] (8 * \step + \x, 7 * \step + \y) rectangle (9 * \step + \x, 6 * \step 
+ \y);
        \fill[gray!40!white] (8 * \step + \x, 6 * \step + \y) rectangle (10 * \step + \x, 4 * \step 
+ \y);
        \fill[gray!40!white] (13 * \step + \x, 0 * \step + \y) rectangle (14 * \step + \x, 1 * 
\step + \y);
        
        \draw[step= \step cm,gray,thick] (0 * \step + \x - 0.01, \y - 0.01) grid (2 * \step + \x, 
14 * \step + \y);
        \draw[step= \step cm,gray,thick] (2 * \step + \x - 0.01, \y - 0.01) grid (4 * \step + \x, 
13 * \step + \y);
        \draw[step= \step cm,gray,thick] (4 * \step + \x - 0.01, \y - 0.01) grid (5 * \step + \x, 
10 * \step + \y);
        \draw[step= \step cm,gray,thick] (5 * \step + \x - 0.01, \y - 0.01) grid (8 * \step + \x, 9 
* \step + \y);
        \draw[step= \step cm,gray,thick] (8 * \step + \x - 0.01, \y - 0.01) grid (9 * \step + \x, 7 
* \step + \y);
        \draw[step= \step cm,gray,thick] (9 * \step + \x - 0.01, \y - 0.01) grid (10 * \step + \x, 
6 * \step + \y);
        \draw[step= \step cm,gray,thick] (10 * \step + \x - 0.01, \y - 0.01) grid (13 * \step + \x, 
4 * \step + \y);
        \draw[step= \step cm,gray,thick] (13 * \step + \x - 0.01, \y - 0.01) grid (14 * \step + \x, 
1 * \step + \y);

        \end{tikzpicture}
        \caption{A Ferrers diagram, with rough cells highlighted (an illustration for $k=3$).}
    \label{fig:triangles}
\end{figure}

We now have to deal with rough Ferrers shapes. Let us say that an outer corner of a Ferrers shape $F$ is \emph{rough}
if its level is smaller than $k$, and \emph{smooth} otherwise. 
More generally, let us say that a cell $(i,j)$ is \emph{rough} if it does not belong to the SW-rectangle 
of any smooth outer corner. See Figure~\ref{fig:triangles}.

\begin{lemma}\label{lem-rough}
Let $F$ be a Ferrers diagram with $n$ rows and $n$ columns, and let $c=(i,j)$ be its rough outer corner. 
Let $F_1$ be the diagram obtained from $F$ by removing the cell $c$, and let $F_2$ be obtained 
from $F$ by deleting column $i$ and row $j$ and closing the gaps. Then for any pattern $A\in S_k$, 
\[
\ct(F,A)=\begin{cases} 1&\text{if $c=(1,1)$,}\\ \ct(F_1,A)+\ct(F_2,A)&\text{otherwise}.\end{cases}
\]
\end{lemma}
\begin{proof}
The case when $c=(1,1)$ is clear, as then $F$ consists of a single cell, and its unique transversal is
$A$-exclusive for every $A\in S_k$. Suppose now that $c\neq (1,1)$. We remark that when $c=(1,n)$ with $n>1$, the 
diagram $F_1$ has $n-1$ rows and $n$ columns, and therefore $\ct(F_1,A)=0$. Similarly, the term $\ct(F_1,A)$ 
vanishes whenever $c=(n,1)$ and $n>1$. However, the general argument below remains valid for these
cases, and no special treatment for them is needed.

Pick a transversal $T\in\cT(F,A)$. If $c$ has value 0 in $T$, delete cell $c$ from $T$ to create a 
transversal $T_1$ of $F_1$. Any permutation contained in $T_1$ is also contained in $T$, hence $T_1$
is $A$-exclusive. If $c$ has value 1 in $T$, delete column $i$ and row $j$ of $T$,
to create a transversal $T_2$ of $F_2$. Again, any permutation occurring in $T_2$ also occurs in $T$, 
hence $T_2$ is $A$-exclusive.

The procedure above describes an injection from $\cT(F,A)$ into the disjoint union of $\cT(F_1,A)$ 
and $\cT(F_2,A)$. To see that it can be inverted, consider the inverse process: to a transversal 
$T_1$ from $\cT(F_1,A)$, we add the cell $c$ filled with 0, and to a transversal $T_2$ from $\cT(F_2,A)$ we 
insert a new column $i$ and row $j$, together with their common cell $c$ filled with~1. We always 
end up with a distinct transversal $T$ of~$F$.

This time, the procedure can create an occurrence of a permutation in $T$ that did not exist in $T_1$ 
or~$T_2$. However, such an occurrence must use the cell $c$, and therefore be confined to the 
SW-rectangle of $c$. By Lemma~\ref{lem-sw}, any such newly created permutation must have size bounded 
from above by the level of $c$, which is smaller than $k$. Thus, $T$ remains $A$-exclusive, and 
the lemma follows.
\end{proof}

We now have all the necessary ingredients for the proof of our main result.

\begin{proof}[Proof of Theorem~\ref{thm-main}]
Consider first a monotone pattern $A\in\{I_k,D_k\}$ and an arbitrary pattern $B\in S_k$. We claim that 
$\ct(F,A)\ge \ct(F,B)$ for any Ferrers diagram~$F$. Let us proceed by induction on the number of cells 
in~$F$, the claim being trivial for $F$ with at most one cell.  

If $F$ is smooth, the claim follows from Lemmas~\ref{lem-monsm} and~\ref{lem-nonsm}.

If $F$ is rough, we choose a rough outer corner $c$ and combine Lemma~\ref{lem-rough} with 
the induction hypothesis to get
\[
\ct(F,A)=\ct(F_1,A)+\ct(F_2,A)\ge \ct(F_1,B)+\ct(F_2,B)=\ct(F,B).
\]
The claim follows. As a consequence, we get $I_k\sim D_k$, and any other co-shape-Wilf class is 
dominated by the class containing $I_k$ and~$D_k$. To see that no non-monotone pattern can be equivalent 
to $I_k$ and $D_k$, consider the square diagram $F$ of size $(k+1)\times(k+1)$. We then have 
$\ct(F,I_k)=\ct(F,D_k)=1$, but for any non-monotone pattern $A\in S_k$, $\ct(F,A)=0$. 

Thus, the pair $\{I_k,D_k\}$ forms a complete co-shape-Wilf class, and it is the maximum in the 
co-shape-Wilf domination order. 

Consider now a pair of non-monotone patterns $A,B\in S_k$. Our aim is to prove the equivalence 
\begin{equation}
\AO(A)\subseteq\AO(B) \iff A\cswo B.\label{eq-iff}
\end{equation}
Let us first prove the `$\implies$' direction of \eqref{eq-iff}. Suppose that 
$\AO(A)\subseteq\AO(B)$, and let us 
prove that for every Ferrers diagram $F$, we have $\ct(F,A)\le\ct(F,B)$, proceeding by induction 
on the size of~$F$. For $F$ with at most one cell, the claim is again trivial. 

For $F$ smooth, the claim follows from Lemma~\ref{lem-nonsm}. For $F$ rough, we again choose a 
rough outer corner $c$ and combine Lemma~\ref{lem-rough} with the induction hypothesis to get
\[
\ct(F,A)=\ct(F_1,A)+\ct(F_2,A)\le \ct(F_1,B)+\ct(F_2,B)=\ct(F,B).
\]

To prove the converse direction of~\eqref{eq-iff}, suppose that $\AO(A)$ is not a subset 
of~$\AO(B)$, and show that there is a diagram $F$ with $\ct(F,A)>\ct(F,B)$. Fix a value 
$p\in\AO(A)\setminus\AO(B)$. Let $F$ be the diagram with two outer corners of level $k$ and one 
inner corner at level~$p$. Explicitly, the three corners have coordinates $(2k-p,k)$, $(k,k)$, 
and $(k,2k-p)$. By Lemma~\ref{lem-nonsm}, $F$ has an $A$-exclusive transversal but no $B$-exclusive one. 
\end{proof}

\section{Consequences}\label{sec-corollary}
Let us now discuss the consequences of Theorem~\ref{thm-main}. One such notable consequence 
is that each pattern is co-shape-Wilf equivalent to its inverse.

\begin{proposition}\label{pro-inv}
A permutation $A$ is co-shape-Wilf equivalent to its inverse~$A^T$. 
\end{proposition}
\begin{proof}
This follows from the fact that $\AO(A)=\AO(A^T)$.
\end{proof}
We remark that standard shape-Wilf equivalence does not share an analogous property: for instance, 
the permutation 2341 is not shape-Wilf equivalent to its inverse 4123, as pointed out by Bloom and 
Elizalde~\cite[p. 8]{BE}.

Recall from Fact~\ref{fac-sum} the relationship between shape-Wilf equivalence and direct sums. 
Can a similar relationship hold for co-shape-Wilf equivalence? Without additional assumptions, 
the answer is no: e.g., we have $12\cswe21$, but not $12\oplus 1\cswe 21\oplus 1$. However, with a 
mild restriction to avoid monotone patterns, we can establish an even more general relationship.

\begin{proposition}
Let $A,A'\in S_k$ and $B,B'\in S_\ell$ be such that $A\cswe A'$ and $B\cswe B'$. Suppose that 
neither $A\oplus B$ nor $A'\oplus B'$ is monotone. Then $A\oplus B\cswe A'\oplus B'$.
\end{proposition}
\begin{proof}
Since neither $A\oplus B$ nor $A'\oplus B'$ is monotone, their co-shape-Wilf equivalence is 
determined by their admissible overlaps. It is easy to observe that 
\[
\AO(A\oplus B)=\AO(A)\cup \{k+j;\; j\in \AO(B)\}.
\]
Since $A\cswe A'$ and $B\cswe B'$, we have $\AO(A)=\AO(A')$ and $\AO(B)=\AO(B')$, and hence 
$\AO(A\oplus B)=\AO(A'\oplus B')$. Given that $A\oplus B$ and $A'\oplus B'$ are 
non-monotone by assumption, this implies $A\oplus B\cswe A'\oplus B'$.
\end{proof}

Let $\cC_k$ be the poset of the co-shape-Wilf equivalence classes of $S_k$, partially ordered by the co-shape-Wilf 
domination order. Let us now focus on the structural properties of this poset.

Theorem~\ref{thm-main} immediately implies that for $k\ge 2$, the poset $\cC_k$ has a unique maximum element, 
namely the equivalence class containing the two monotone permutations.
We may wonder, however, which permutations, if any, dominate among the non-monotone ones. 
We will give a complete answer, but need some preparation.

A permutation $A$ is \emph{layered} if it is a direct sum of a sequence of decreasing permutations. 
Equivalently, a permutation is layered if it avoids both 231 and 312~\cite{SIMION}. 

An \emph{increasing run} in a permutation $A=(a_1,a_2,\dotsc,a_k)$ is a consecutive sequence of elements 
$a_i, a_{i+1},\dotsc,a_{i+j}$ in which each element except the first is one larger than the previous one. A decreasing run is defined symmetrically. The following result is due to Homberger~\cite[Lemma 5]{Homberger}.

\begin{fact}\label{fac-hom}
    Let $A=(a_1,a_2,\dotsc,a_k)$ be a permutation. Suppose that there is a permutation $B\in S_{k-1}$ 
    which has two occurrences in~$A$, such that one of them covers all the elements of $A$ except $a_i$ 
    and the other covers all the elements of $A$ except~$a_j$. Then $a_i$ and $a_j$ belong to a common 
    increasing or decreasing run of~$A$.
\end{fact}

Fact~\ref{fac-hom} will help us characterize the permutations with largest possible set of admissible overlaps.
\begin{proposition}\label{pro-layered}
Let $A\in S_k$ be a permutation. Then $\AO(A)=\{0\}\cup[k]$ if and only if $A$ is layered.
\end{proposition}
\begin{proof}
It is easy to check that every layered permutation $A$ satisfies $\AO(A)=\{0\}\cup[k]$. To prove 
the converse, assume that $A$ satisfies $\AO(A)=\{0\}\cup[k]$, and suppose for contradiction that 
$A$ is not layered. Let $A_{\le j}$ be the subpermutation induced by the leftmost $j$ elements of~$A$, which 
by assumption is equal to the one induced by the $j$ bottommost elements of~$A$. 

Choose $j$ smallest such that $A_{\le j}$ is not layered. Then $A_{\le j}$ contains a copy of $231$ or of $312$. Moreover,
$A_{\le j-1}$ is layered by assumption, and $A_{\le j-1}$ can be obtained from $A_{\le j}$ by deleting its topmost element,
and also by deleting its rightmost element. By Fact~\ref{fac-hom}, the topmost and the rightmost element 
of $A_{\le j}$  belong to the same run (possibly the two elements coincide). 

On the other hand, any copy of $231$ or of $312$ in $A_{\le j}$
must contain both the topmost element and the rightmost element of $A_{\le j}$, otherwise the copy 
would also be present in 
$A_{\le j-1}$, and $A_{\le j-1}$ would not be layered. But the topmost and rightmost elements of any copy of 
$231$ or $312$ cannot be part of the same run in $A_{\le j}$, since the `2' in a copy of $231$ or the `1' in 
the copy of $312$ would interrupt the run. This is a contradiction.
\end{proof}

\begin{corollary}\label{cor-max}
For $k\ge 3$, the set of non-monotone layered permutations in $S_k$ forms 
a co-shape-Wilf equivalence class, and this class is the unique co-atom of the partial order~$\cC_k$.
\end{corollary}

Let us now look at the opposite extremity of~$\cC_k$.
\begin{proposition}\label{pro-minimum}
For any $k\ge 1$, the poset $\cC_k$ has a unique minimum, consisting of the class 
\[M=\{A\in S_k;\; \AO(A)=\{0,1,k\}\}.
\]
\end{proposition}
\begin{proof}
We only need to prove that $S_k$ contains at least one permutation $A$ with $\AO(A)=\{0,1,k\}$. Since every 
permutation $A\in S_k$ satisfies $\{0,1,k\}\subseteq\AO(A)$, it follows from
Theorem~\ref{thm-main} that the permutations for which equality holds form the unique minimum class. 
As an example of a permutation with this property, consider $A=(2,3,\dotsc,k,1)$.
\end{proof}

\begin{proposition}\label{pro-chain}
For $k\ge 3$, the longest chain in $\cC_k$ has $k$ elements.
\end{proposition}
\begin{proof}
Let $X_1\cswos X_2\cswos \dotsb\cswos X_m$ be the longest chain in $\cC_k$, and choose a representative $A_i$ in each class~$X_i$.
As we know from Corollary~\ref{cor-max}, $X_m$ is the class of monotone permutations and $X_{m-1}$ the class of 
non-monotone layered permutations. In addition, the sets $\AO(A_1), \AO(A_2), \dotsc, \AO(A_{m-1})$ must form a strict inclusion
chain. Since each of these sets has cardinality between $3$ and $k+1$, this inclusion chain has at most $k-1$ elements.
In particular, no chain in $\cC_k$ has more than $k$ elements. 

To see that $\cC_k$ has a chain with $k$ elements, define for $j\ge 2$ the permutations $R_j=(2,3,4,\dotsc,j,1)\in S_j$ and $R_1=1$.
Then for $j\in[k]$ consider the permutations $A_j=D_j\oplus I_{k-j}$, with $I_0$ taken to be the empty permutation. Note that $\AO(A_j)=\{0,1\}\cup\{j,j+1,\dotsc,k\}$, 
where in addition $A_1=I_k$ is monotone, while $A_2$ is non-monotone layered. 
It follows that the co-shape-Wilf domination order contains the strict chain
\[
A_k\cswos A_{k-1}\cswos\dotsb\cswos A_2\cswos A_1.\qedhere
\]
\end{proof}

How many co-shape-Wilf classes does $\cC_k$ contain? The simple observation that for any $A\in S_k$ we have 
\[
\{0,1,k\}\subseteq \AO(A)\subseteq \{0\}\cup[k]
\]
implies, together with Theorem~\ref{thm-main}, that for any $k\ge 3$ there are at most $2^{k-2}+1$ classes in~$\cC_k$. 
However, Kim's combinatorial characterization of $j_2$-sets presented in Fact~\ref{fac-kim} allows us to deduce 
a more precise estimate. Let $a_k$ be the number of $j_2$-sets whose maximum element is~$k$. Kim has obtained a 
generating function formula for the counting sequence $a_k$. We reproduce Kim's argument here for 
the sake of completeness.

\begin{proposition}[Kim \protect{\cite[Corollary 4.5]{Kim}}]\label{pro-gf}
Let $a_k$ be the number of $j_2$-sets with maximum element~$k$, with $a_0=a_1=1$, and let 
$A(x)=\sum_{k=0}^\infty a_kx^k$. Then
\[
A(x)=\frac{1}{1-x\prod_{i=2}^{\infty}\frac{1}{1-x^i}}.
\]
\end{proposition}
\begin{proof}
Let $S=\{0=s_0<s_1<s_2<\dotsb<s_m=k\}$ be a $j_2$-set with maximum~$k$, with $k\ge 1$. Define its difference sequence 
$D(S)=(d_1,d_2,\dotsc,d_m)$ by $d_i=s_i-s_{i-1}$. Note that $\sum_{i=1}^m d_i=k$.  Note also that $d_1$ equals 1, 
and for any $i>1$, Fact~\ref{fac-kim} states that $d_i$ is either equal to $1$ or greater than or equal to $d_{i-1}$. 
It follows that the sequence $D(S)$ can be uniquely partitioned into consecutive blocks where each block has exactly 
one entry equal to 1 and is non-decreasing. Up to reversal of entries, such blocks can be viewed as integer partitions that have exactly one part equal to~1.

For instance, $S=\{0,1,3,5,6,7,11\}$ yields $D(S)=(1,2,2,1,1,4)$ 
which can be partitioned into blocks $(1,2,2)$, $(1)$ and $(1,4)$. 

Conversely, any finite sequence $D=(d_1,\dotsc,d_m)$ obtained by concatenating blocks that are non-decreasing and 
have a single entry equal to 1 is equal to $D(S)$ for a $j_2$-set $S$ whose maximum is $\sum_{i=1}^m d_i$. 

Let $b_j$ be the number of integer partitions of size $j$ having a single entry equal to~1,
and let $B(x)=\sum_{j=1}^\infty b_j x^j$ be the corresponding generating function.
We easily observe that
\[
B(x)=x\prod_{i=2}^\infty \frac{1}{1-x^i}.
\]
Given that the $j_2$-sets correspond bijectively to arbitrary concatenations of sequences enumerated by $B(x)$, we 
conclude that 
\[
\sum_{k=0}^\infty a_k x^k=\frac{1}{1-B(x)}=\frac{1}{1-x\prod_{i=2}^{\infty}\frac{1}{1-x^i}}.\qedhere
\]
\end{proof}

In the terminology of Flajolet and Sedgewick~\cite[Section V.2]{FlajoletSedgewick}, the above combinatorial 
derivation is an example of the supercritical sequence schema. We apply their general tools, specifically their 
Theorem~V.1, to this example. Let us again use the auxiliary series $B(x)=x\prod_{i=2}^\infty \frac{1}{1-x^i}$ 
from the previous proof, and let $b_k$ denote again the coefficient of degree $k$ in its expansion. 

\begin{proposition}\label{pro-asymp}
Let $c_k$ be the number of co-shape-Wilf equivalence classes in~$\cC_k$. Then, for some $\xi<1$,
\[
c_k=C\rho^{-k}\left(1+O(\xi^n)\right),
\]
where $\rho\approx 0.525253\dots$ is the positive solution of the equation $B(\rho)=1$ and $C\approx 0.319847\dotsc$ 
is equal to $\frac{1}{\rho B'(\rho)}$. 
\end{proposition}
\begin{proof}
As we know, $c_k=a_k+1$ for $k\ge 3$, where $a_k$ is the number of $j_2$-sets with maximum element~$k$. 
We therefore need to show that the $a_k$ satisfy the asymptotics given in the proposition.
As shown in Proposition~\ref{pro-gf}, the generating function of $j_2$-sets is equal to $\frac{1}{1-B(x)}$. 
The number $b_k$ is bounded from above by the number of integer partitions of $k$, and 
classical estimates on the number of integer partitions~\cite{HardyRamanujan} imply that the $b_k$ are bounded by
$\exp(O(\sqrt{k}))$. Together with the fact that $b_k\ge 1$ for $k\ge 3$, this shows that $B(x)$ has radius 
of convergence equal to~1, with $\lim_{x\to 1-} B(x)=+\infty$. 
More precise asymptotics of $b_k$ can be deduced from results on partitions without small 
summands~\cite{DixmierNicolas} but the precision is not needed here. We remark that $B(x)$ is strongly aperiodic in 
the sense of Flajolet and Sedgewick~\cite[Theorem V.1]{FlajoletSedgewick}, since $b_1=1$.

The function $A(x)$ then has the radius of convergence $\rho$ which is the unique positive solution of $B(\rho)=1$, 
and it satisfies the assumptions of the supercritical sequence 
schema~\cite[Theorem V.1]{FlajoletSedgewick}, which yields the estimates stated above.
\end{proof}

\section{Concluding Remarks}
We have given a full characterization of the co-shape-Wilf equivalence classes and their domination order~$\cC_k$. 
From these results, it follows in particular that the number of equivalence classes in $\cC_k$ is asymptotically
smaller than~$k!$. This is a phenomenon known as \emph{Wilf collapse}, which has been previously studied in the
context of restricted permutation classes~\cite{AlbertJelinekOpler,AlbertJelinekOpler2,AlbertLi}. 

It is natural to ask what fraction of the permutations in $S_k$ belongs to a given co-shape-Wilf class in~$\cC_k$. 
For instance, what is the probability that a random permutation $A\in S_k$ satisfies $\AO(A)=\{0,1,k\}$, and what can 
we say about its limit as $k$ tends to infinity? More generally, for a finite set $X$ of non-negative integers
containing both $0$ and $1$, what can we say about the limiting probability that a uniformly random $A\in S_k$ 
satisfies $\AO(A)=X\cup\{k\}$? Of potential relevance here is the result of Kim~\cite[Theorem 1.5]{Kim}, 
who showed that for every $A\in S_\ell$ and $B\in S_m$, the probability that in a random permutation $P\in S_k$,
the leftmost $\ell$ elements induce a copy of $A$ and the bottommost $m$ elements induce a copy of $B$ tends to
$\frac{1}{\ell!m!}$ as $k\to\infty$.

\bibliographystyle{plainurl}
\bibliography{refs}

\end{document}